\documentclass[12pt,oneside,leqno]{amsart}
\usepackage[margin=1in]{geometry}
\usepackage{amsmath}
\usepackage{amsthm}
\usepackage{amsfonts}
\usepackage{amssymb}
\usepackage{stmaryrd}
\usepackage[hidelinks]{hyperref}
\usepackage{tikz}
\usetikzlibrary{cd}
\usepackage{mathrsfs}

\usepackage[nobysame]{amsrefs}

\makeatletter
\renewcommand{\eqref}[1]{\textup{(\ignorespaces\ref{#1}\unskip\@@italiccorr)}}
\def\maketag@@@#1{\hbox{\m@th\normalfont\bfseries#1}}
\makeatother

\numberwithin{equation}{section}
\numberwithin{figure}{section}

\theoremstyle{plain}
\newtheorem{thm}[equation]{Theorem}
\newtheorem{lemma}[equation]{Lemma}
\newtheorem{cor}[equation]{Corollary}
\newtheorem{prop}[equation]{Proposition}
\newtheorem{example}[equation]{Example}

\theoremstyle{definition}
\newtheorem{definition}[equation]{Definition}
\newtheorem{question}[equation]{Question}

\newcommand{\Q}{\ensuremath \mathbb{Q}}
\newcommand{\R}{\ensuremath \mathbb{R}}
\newcommand{\C}{\ensuremath \mathbb{C}}
\newcommand{\Z}{\ensuremath \mathbb{Z}}
\newcommand{\N}{\ensuremath \mathbb{N}}

\newcommand{\F}{\ensuremath \mathbb{F}}

\DeclareMathOperator{\Hom}{Hom}

\DeclareMathOperator{\ch}{char}
\DeclareMathOperator{\Gal}{Gal}

\begin{document}

\title[Degree sets for fields with small extensions]{Degree sets for fields with small extensions}

\author{Darrin Doud}
\address{Department of Mathematics, Brigham Young University, Provo, UT 84602, USA}
\email{doud@math.byu.edu}

\author{David Leep}
\address{Department of Mathematics, University of Kentucky, Lexington, KY 40506-0027 USA}
\email{leep@uky.edu}

\author{Pace P.\ Nielsen}
\address{Department of Mathematics, Brigham Young University, Provo, UT 84602, USA}
\email{pace@math.byu.edu}

\date{\today}


\begin{abstract}
If a field has an extension of small degree, we completely characterize what other extension degrees must generally occur.  This includes the case when a field has a Galois extension with Galois group $A_5$, the smallest noncyclic simple group.
\end{abstract}

\begingroup
\def\uppercasenonmath#1{} % this disables uppercasing title
\let\MakeUppercase\relax % this disables uppercasing authors
\maketitle
\endgroup

\section{Introduction}

Let $F$ be a field, and let $\overline{F}$ be a fixed algebraic closure of $F$.  There are many ways to measure just how close $F$ approaches to $\overline{F}$.  For example, one might consider the cardinality of a minimal set
\[
S\subseteq \overline{F}\setminus F
\]
such that $F$ is a maximal subfield of $\overline{F}$ with respect to the condition $S\cap F=\emptyset$.  In other words, following evocative terminology coined by Lang \cite{Lang}*{Page 325}, this cardinality measures just how big a hole one must dig to get from $\overline{F}$ to $F$.  Explicit characterizations have been found for fields avoiding up to three elements; see the papers \cite{Quigley}, \cite{McCarthy}, \cite{Dig1}, and \cite{Dig2}, in the given order.

Another way to measure how far $F$ differs from $\overline{F}$ is to study the lattice of intermediate fields $F\subseteq K\subseteq \overline{F}$.  A seminal result along these lines, first proved by Artin and Schreier, is that there are finitely many intermediate fields exactly when $\overline{F}=F(\sqrt{-1})$.

Instead of studying all intermediate fields, we could focus our attention on those fields that have finite degree over $F$, and investigate the set $S(F)$ of such degrees.  Basic properties of $S(F)$ were established in \cite{GS}.  It appears that there has been very little subsequent work directly studying $S(F)$, perhaps because there are some notable errors in \cite{GS}.  (For example, Theorem 13 is incorrect, as noted in \cite{PZ}.  Theorem 9 is also incorrect, as noted in \cite{Dig1}.  Also, the proof of Theorem 1 has a fixable error.)  However, there is an extensive literature on refined questions, such as the Galois extension problem; readers are directed to \cite{BergSchultz} and the surrounding literature for some recent work in that area.

In this paper, we continue the study of $S(F)$, answering the following question fully:
\[
\text{For each $S\subseteq \{1,2,3,4\}$, if $S\subseteq S(F)$, what other integers must belong to $S(F)$?}
\]
We also handle the case when $5\in S(F)$.  In particular, we are able to prove that the degree set for each field having an $A_5$-extension contains a unique, minimal degree set.  That complicated degree set is described in Theorem \ref{Thm:A5}.

There are a few key ingredients that play important roles in our analysis.  First, and most central, is an old result of Whaples \cite{Whaples}, later extended by Kuyk and Lenstra \cite{KuykLenstra}, about fields with a cyclic extension of prime degree; see Theorem \ref{Thm:Whaples} and Proposition \ref{Prop:CpStartspInftyChain}.  Second, we will appeal to a difficult theorem of Merkurjev and Suslin \cite{MerkSus} to obtain a lifting lemma; see Lemma \ref{Lemma:MSinAction}.  We will only apply this theorem in a few specific cases, and so it could be replaced by direct computations if desired.  Finally, we reframe the concept of Frattini covers from group theory in terms of \emph{tidy extensions} of fields; see Definition \ref{Def:Tidy}.

Throughout, $F$ will be a field.  Overline notation solely denotes passage to a fixed algebraic closure.  To make the paper accessible to a wider audience, and to avoid unnecessary clutter, we use the Magma computational algebra system to perform group-theoretic computations for small, finite groups $G$.  These computations include: describing irreducible modules over $F[G]$ when $F$ is a finite field, providing basic facts about certain (usually nonsplit, central) extensions of $G$, and calculating specific cohomology modules.  Experts will recognize that most of these computations could be justified in other ways.

\section{Basic facts and examples}\label{Section:2}

As mentioned in the introduction, this paper is focused on the following invariant of fields.

\begin{definition}
The \emph{degree set} of a field $F$ is
\[
S(F):=\{n\in \Z_{\geq 1}\, :\, \text{there is some field extension $K/F$ of degree $n$}\}.
\]
\end{definition}

In the definition it makes no difference whether or not we make the additional restriction that $K\subseteq \overline{F}$, so for convenience hereafter we will often make such a restriction.  As noted in \cite{GS}, the degree set has another fundamental characterization, as follows.

\begin{prop}
For each field $F$, the set $S(F)$ is exactly the collection of degrees of irreducible polynomials in $F[x]$.
\end{prop}
\begin{proof}
If $f(x)\in F[x]$ is irreducible, then it is not constant.  Letting $\alpha\in \overline{F}$ be a root of $f(x)$ we have $\deg(F(\alpha)/F)=\deg(f(x))$.

Conversely, suppose that $K/F$ is a degree $n$ extension, with $K\subseteq \overline{F}$.  If $K/F$ is separable, then by the primitive element theorem we can write $K=F(\alpha)$ for some $\alpha\in \overline{F}$.  Letting $m_{\alpha,F}(x)\in F[x]$ be the minimal polynomial of $\alpha$, it is irreducible and $\deg(m_{\alpha,F}(x))=n$.

Now consider when $K/F$ is not separable, so $F$ is not perfect.  Letting $K_s$ be the separable part of $K/F$, then as before write $K_s=F(\alpha)$ for some $\alpha\in \overline{F}\setminus\{0\}$.  Let $p$ be the characteristic of $F$.  Note that $n/\deg(m_{\alpha,F}(x))=p^m$ for some integer $m\geq 1$.  If $\alpha\notin K_s^p$, then $m_{\alpha,F}(x^{p^m})$ is irreducible of degree $n$.  Now consider the case when $\alpha\in K_s^p$.  Since $F$ is not perfect, fix some $t\in F\setminus F^p$.  Then $F(\alpha t)=F(\alpha)$, and $\alpha t\notin K_s^p$ (else $t^{1/p}\in K_s$, which would contradict the fact that $K_s/F$ is separable).  So, $m_{\alpha t,F}(x^{p^m})$ is irreducible of degree $n$.
\end{proof}

A fundamental fact that we will use freely is that if $m,n\in S(F)$ with $\gcd(m,n)=1$, then $mn\in S(F)$.  (For the proof, just take the compositum in $\overline{F}$ of extensions of degree $m$ and degree $n$.)  In practice, this means that we will often focus on showing the existence of extensions of prime-power order.  We next introduce the following useful notation, slightly modifying similar notation from \cite{GS}.

\begin{definition}
The set of positive primes in $\Z$ is denoted
\[
\mathbb{P}:=\{2,3,5,7,11,\ldots\}.
\]
Given a subset $P\subseteq \mathbb{P}$ (possibly empty, possibly infinite) let
\[
N_P:=\{m\in \Z_{\geq 1}\, :\, \text{the prime divisors of $m$ belong to $P$}\},
\]
and when $P$ consists only of odd primes also let $M_P:=N_P\cup 2N_P$.
\end{definition}

For instance, $N_{\{3\}}=\{3^n\, :\, n\in \Z_{\geq 0}\}$, which is the set of nonnegative powers of $3$, and
\[
M_{\{3\}}=\{3^n\, :\, n\in \Z_{\geq 0}\}\cup \{2\cdot 3^n\, :\, n\in \Z_{\geq 0}\}.
\]
We will find that these types of collections are connected, in many different ways, to degree sets.  For instance, it is not difficult to ``close'' a degree set under multiplication by a collection of primes, as follows.

\begin{prop}\label{Prop:ExtendingDegreeSets}
For each subset $P\subseteq \mathbb{P}$ and each field $F$, there exists a field $K$ such that
\[
S(K)= N_P\cdot S(F).
\]
\end{prop}
\begin{proof}
We will construct $K$ as an infinite extension of $F$.  Let $P':=\mathbb{P}\setminus P$ and consider the localization $\Gamma:=\Z P'^{-1}\subseteq \Q$.  Note that $\Gamma$ is an ordered abelian group, by restricting the usual ordering on $\Q$.  Take $K$ to be the field of Hahn series with coefficients from $F$ and values from $\Gamma$, denoted $K=F((x^{\Gamma}))$.  Recall that the elements of $K$ are formal series of the form $\sum_{s\in S}c_s x^s$, where $S\subseteq \Gamma$ is a well-ordered subset, and $c_s\in F\setminus\{0\}$ for each $s\in S$.  When $S\neq \emptyset$, the number $\min(S)\in \Gamma$ is called the ``standard'' valuation, denoted $\nu$.

It is well known that the degree of any finite extension of $K$ is the product of the ramification index and the inertia degree.  (In other words, $K$ is said to be henselian and defectless; see \cite{Kuhlmann}*{Theorem 11.27}).  The ramification index is the index of $\Gamma$ in some finite extension inside its divisible closure $\Q$; by construction of $\Gamma$, this is a number in $N_P$.  As $F$ is the residue field of $(K,\nu)$, the inertia degree is a member of $S(F)$.  Thus, $S(K)\subseteq N_P\cdot S(F)$.

For the reverse inclusion, let $a\in N_P$ and $b\in S(F)$.  Thus, we can fix a finite extension $F'/F$ with $F'\subseteq \overline{F}$ and $\deg(F'/F)=b$.  Viewing $K$ as a subfield of $\overline{F}((x^{\Q}))$, we see that the extension $K(x^{1/a},F')/K$ has degree $ab$.
\end{proof}

\begin{cor}\label{Cor:BasicDegreeSets}
For each subset $P\subseteq \mathbb{P}$, the set $N_P$ is a degree set, as is $M_P$ when $2\notin P$.
\end{cor}
\begin{proof}
The first part follows from Proposition \ref{Prop:ExtendingDegreeSets} when $F$ is any algebraically closed field (like $\C$).  For the second part, instead take $F$ to be any real closed field (like $\R$).
\end{proof}

The sets $M_P$ only rarely occur as degree sets, because normally if $2\in S(F)$, then further $N_{\{2\}}\subseteq S(F)$.  To help make this more precise, recall that a field $F$ is \emph{Euclidean} when it is an ordered field where the nonnegative elements are exactly the squares.  Our next result shows that the degree sets $M_P$ cannot occur for non-Euclidean fields.

\begin{lemma}\label{Lemma:Euclidean2}
Let $F$ be a field.  Every finite extension of $F$ has a quadratic extension if and only if $2\in S(F)$ and $F$ is not Euclidean.  When these conditions hold, $N_{\{2\}}\cdot S(F)= S(F)$, and hence $N_{\{2\}}\subseteq S(F)$.
\end{lemma}
\begin{proof}
$(\Rightarrow)$: Since $F$ is a finite extension of itself, it has a quadratic extension $K$ by hypothesis, and so $2\in S(F)$.  Since $K$ also has a quadratic extension by hypothesis, the field $F$ is not Euclidean by \cite{LamQF}*{Theorem VIII.1.7}.

$(\Leftarrow)$:  When $F$ is not closed under square-roots, this direction of the proof is precisely the contrapositive of \cite{LamQF}*{Corollary VIII.5.11}.  Since $2\in S(F)$, the only remaining case is when the characteristic of $F$ is $2$ and $F$ has a separable quadratic extension $K_1$.

By \cite{Lang}*{Theorem VII.6.4(i)}, then $K_1/F$ is an Artin-Schreier extension.  Appealing to \cite{Jacobson2}*{Lemma 3 of Section 11.7}, then $K_1$ likewise has a separable quadratic extension $K_2$.  (This was the key step in the work of Artin and Schreier, but nowadays it is handled via Witt vectors; see \cite{Jacobson2}*{Theorem 8.32}.)

Recursively repeating these arguments, we have a chain of separable quadratic extensions
\[
F=K_0\subsetneq K_1\subsetneq \ldots,
\]
all belonging to $\overline{F}$ (without loss of generality).  Given a finite extension $K/F$ (also in $\overline{F}$), fix $m\in \Z_{\geq 1}$ to be minimal such that $K_m\nsubseteq K$.  Then $KK_m/K$ is a quadratic extension.

The final sentence of the lemma is  now immediate.
\end{proof}

It is possible for $N_{\{2\}}\subseteq S(F)$ to hold when $F$ is Euclidean.  For instance, the field $\Q_{\rm cons}$ of real constructible numbers (i.e., the minimal subfield of $\R$ closed under square-roots) has extensions of every possible degree (see \cite{LamQF}*{Corollary VII.7.11}) even though it is Euclidean.

We end this section by collecting a few more facts about Euclidean fields into the following proposition.  Note that by $\sqrt{-1}$ we will always mean a fixed root of $x^2+1$ in $\overline{F}$.

\begin{prop}\label{Prop:DisallowEuclidean}
A field $F$ is Euclidean if and only if  $2\in S(F)\setminus S(F(\sqrt{-1}))$.  When $F$ is Euclidean, $F(\sqrt{-1})$ is the only quadratic extension of $F$ in $\overline{F}$, and $F$ has characteristic $0$ with exactly one field ordering.  Moreover, if $F_0\subsetneq F$ is a subfield of finite index, then $F_0$ is Euclidean, $\deg(F/F_0)$ is odd, and $F/F_0$ is not Galois.
\end{prop}
\begin{proof}
The first sentence is the equivalence of conditions (1) and (3) of \cite{LamQF}*{Theorem VIII.1.7}.  The second sentence is a special consequence of \cite{LamQF}*{Proposition VIII.1.6}.

The first part of the third sentence is \cite{LamQF}*{Corollary VIII.5.12}.  Next, an even index subfield $F_0$ is disallowed by \cite{BL}*{Proposition 2.4}, since if $F$ were Euclidean, then it and $F_0$ would both have a unique ordering.  Similarly, $F$ cannot have any nontrivial automorphism of finite order (such as a Galois automorphism fixing $F_0$) as that would contradict the existence of a unique field ordering.
\end{proof}

As a consequence of Proposition \ref{Prop:DisallowEuclidean}, no Euclidean field $F$ can have a chain $F\subseteq K\subseteq L$ of degree $2$ extensions.  Thus, although $\Q_{\rm cons}$ has a degree $4$ extension $M$, there is no field strictly between $\Q_{\rm cons}$ and $M$.

\section{Prime degree chains of extensions}

Let $p\in \mathbb{P}$.  An important situation in our work will be when a field $F$ has a $\Z_{\geq 0}$-indexed chain of extensions
\[
F=K_0\subsetneq K_1\subsetneq K_2\subsetneq \ldots
\]
where $\deg(K_{n+1}/K_n)=p$ for each $n\in \Z_{\geq 0}$.  If this holds, we will say $F$ has a \emph{$p$-chain}.  When the consecutive extensions $K_{n+1}/K_n$ are additionally all separable, we call it a \emph{separable $p$-chain}.  Inseparable $p$-chains and Galois $p$-chains are defined similarly.  An even stronger situation occurs when $K_{n}/K_0$ is Galois for each $n\in \Z_{\geq 0}$, with $\Gal(K_{n}/K_0)\cong C_{p^n}$, in which case we say $F$ has a \emph{$p^{\infty}$-chain}.

Generalizing an argument implicit in Lemma \ref{Lemma:Euclidean2}, we have an alternative characterization for the situation where all finite extensions of a field have $p$-chains.

\begin{lemma}\label{Lemma:pChain}
Let $p\in \mathbb{P}$ and let $F$ be a field.  The following are equivalent:
\begin{itemize}
\item[\textup{(1)}] Every finite extension of $F$ has a $p$-chain.
\item[\textup{(2)}] $p\in S(K)$ for each finite extension $K/F$.
\end{itemize}
When these equivalent conditions hold, any degree $p$ extension of $K$ starts a $p$-chain, and $N_{\{p\}}\cdot S(F)=S(F)$.  Consequently, $N_{\{p\}}\subseteq S(F)$ and equality can occur.
\end{lemma}
\begin{proof}
$(1)\Rightarrow (2)$: This is a tautological weakening.

$(2)\Rightarrow (1)$: From the fact $p\in S(K)$, we have a degree $p$ extension $K=K_0\subsetneq K_1$.  Since $K_1/F$ is finite, $p\in S(K_1)$.  Iterating leads to a $p$-chain
\[
K=K_0\subsetneq K_1\subsetneq \ldots.
\]

The remaining parts are similarly immediate, except the equality claim.  For equality, one can appeal to \cite{Quigley}, taking a subfield of $\overline{\Q}$ maximal with respect to not containing $\sqrt[p]{2}$.
\end{proof}

In our work we will primarily be concerned with Galois $p$-chains.  To take advantage of the Galois hypothesis, we will need the following classical theorem (see \cite{Lang}*{Theorem VI.1.12} for a full proof).

\begin{lemma}[Theorem on natural irrationalities] \label{Lemma:NaturalIrrational}
For each field $F$ and each subfield $L\subseteq \overline{F}$ of its algebraic closure, if $L/(L\cap F)$ is Galois, then $LF/F$ is Galois, and
\[
\Gal(LF/F)\cong \Gal(L/(L\cap F)).
\]
Moreover, the isomorphism is given by $\sigma\mapsto \sigma|_L$.
\end{lemma}

Leveraging our work from Section \ref{Section:2}, we can improve on Lemma \ref{Lemma:pChain} to describe when a field has a separable $2$-chain.

\begin{prop}\label{Prop:Sep2Chain}
Let $F$ be a field.  The following are equivalent:
\begin{itemize}
\item[\textup{(1)}] Every finite extension of $F$ has a separable \textup{(}equivalently, Galois\textup{)} $2$-chain.
\item[\textup{(2)}] Every finite extension of $F$ has a $C_2$-extension.
\item[\textup{(3)}] $F$ has a separable \textup{(}equivalently, Galois\textup{)} $2$-chain.
\item[\textup{(4)}] $F$ has a $C_2^2$-extension or $C_4$-extension.
\item[\textup{(5)}] $F$ has a $C_2$-extension and is not Euclidean.
\end{itemize}
\end{prop}
\begin{proof}
$(1)\Rightarrow (2)$: This is a tautological weakening, since every separable quadratic extension is Galois, with Galois group isomorphic to $C_2$.

$(2)\Rightarrow (1)$: Use the same iterative construction from the proof of Lemma \ref{Lemma:pChain}.

$(2)\Rightarrow (4)$: By hypothesis, $F$ has a $C_2$-extension $K$.  As $K/F$ is finite, $K$ has a $C_2$-extension $L$.  The Galois closure of $L/F$ will have a nontrivial finite Galois $2$-group $G$ that is not isomorphic to $C_2$.  By standard knowledge of $2$-groups, there is some $N \trianglelefteq G$ such that $G/N$ is either isomorphic to $C_2^2$ or $C_4$.  The fixed field of $N$ is the extension we seek.

$(4)\Rightarrow (5)$: This is immediate from Proposition \ref{Prop:DisallowEuclidean}.

$(5)\Rightarrow (3)$: If $F$ has characteristic $2$, we constructed a separable $2$-chain in the proof of Lemma \ref{Lemma:Euclidean2}.  So we may assume ${\rm char}(F)\neq 2$.

Setting $K_0=F$, then by hypothesis there is a $C_2$-extension $K_1/K_0$.  Note that $K_1$ is not Euclidean by Proposition \ref{Prop:DisallowEuclidean}, having an even index subfield.  By Lemma \ref{Lemma:Euclidean2}, $K_1$ has a quadratic extension $K_2$.  It is not inseparable, by characteristic considerations.  Iterating, we obtain the needed separable $2$-chain.

$(3)\Rightarrow (2)$: Fix a separable $2$-chain
\[
F=K_0\subsetneq K_1\subsetneq \ldots,
\]
and fix a finite extension $K/F$.  There is then a minimal index $m\in \Z_{\geq 1}$ such that $K_m\nsubseteq K$.  Then $KK_m/K$ is a $C_2$-extension.
\end{proof}

When $p\neq 2$, then Galois $p$-chains occur quite often, and can automatically be upgraded to $p^{\infty}$-chains, as follows.

\begin{thm}\label{Thm:Whaples}
Let $p\in \mathbb{P}$ and let $F$ be a field.  The following are equivalent:
\begin{itemize}
\item[\textup{(1)}] Every finite extension of $F$ has a $p^{\infty}$-chain.
\item[\textup{(2)}] $F$ has a $p^{\infty}$-chain.
\item[\textup{(3)}] $F$ has a $C_p$-extension when $p\neq 2$, or a $C_4$-extension when $p=2$.
\end{itemize}
When these equivalent conditions hold, we have $N_{\{p\}}\cdot S(F)=S(F)$.  Thus, $N_{\{p\}}\subseteq S(F)$ and equality can occur.
\end{thm}
\begin{proof}
Throughout this proof we work only with subfields of $\overline{F}$, without loss of generality.  Note that $(1)\Rightarrow (3)$ is trivial.

$(3)\Rightarrow (2)$:  This is a theorem of Whaples \cite{Whaples}, with the proof corrected by Wenzel \cite{Wenzel}.  We remark that Whaples's result, in part or whole, has been rediscovered multiple times; see \cite{KuykLenstra} for one example.  More context for this result can be found in Section 18.6 of \cite{FriedJarden}.

$(2)\Rightarrow (1)$: Fix a $p^{\infty}$-chain
\[
F=K_0\subsetneq K_1\subsetneq \ldots
\]
and fix a finite extension $K/F$.  By finiteness, there exists some minimal index $m\in \Z_{\geq 1}$ such that $K_m\nsubseteq K$.  Lemma \ref{Lemma:NaturalIrrational} then implies that $KK_m/K$ is Galois and cyclic of degree $p$ (and in the case when $p=2$, then $KK_{m+1}/K$ is Galois and cyclic of degree $4$).  So appealing to the theorem of Whaples once more, $K$ has a $p^{\infty}$-chain.

The final two sentences are immediate; the equality claim follows from the same construction as at the end of Lemma \ref{Lemma:pChain}.
\end{proof}

When $F$ has a $p^{\infty}$-chain, not every cyclic Galois extension of degree $p$ will necessarily start a $p^{\infty}$-chain.  Yet, by an easy application of Theorem \ref{Thm:Whaples}, it does start a $p$-chain
\[
K_0\subsetneq K_1\subsetneq \ldots
\]
with $K_{n+1}/K_n$ Galois for each $n\in \Z_{\geq 0}$.  With a little more work, we can even guarantee that $K_n/K_0$ is Galois with Galois group isomorphic to $C_{p^{n}}$ or $C_p\times C_{p^{n-1}}$.

There is an important exception to this limitation.

\begin{prop}\label{Prop:CpStartspInftyChain}
Let $p\in \mathbb{P}$, let $F$ be a field, and let $\mu_{p^{\infty}}$ be the set of all power-of-$p$ roots of unity in $\overline{F}$.  If $[F(\mu_{p^{\infty}}):F]<\infty$, and further $F(\mu_{p^{\infty}})= F$ when $p=2$, then every $C_p$-extension of $F$ is the start of a $p^{\infty}$-chain.
\end{prop}
\begin{proof}
This is \cite{KuykLenstra}*{Theorem 2}, except when $p=2$ and $\ch(F)\neq 2$.  In that last case, let $K_1/F$ be a $C_2$-extension.  Then, $K_1=F(\alpha)$ where $\alpha$ is a root of an irreducible polynomial $x^2-a\in F[x]$.  For each integer $n\geq 1$, the polynomial
\[
f_n(x):=x^{2^{n}}-a\in F[x]
\]
is also irreducible by \cite{Lang}*{Theorem VI.9.9.1}.  (The condition $a\notin -4F^4$ follows from the fact that $a$ is not a square and $\sqrt{-1}\in F(\mu_{2^{\infty}})=F$.)  Letting $K_n$ be the splitting field of $f_n(x)$, then $K_n/F$ is a cyclic extension of degree $2^n$ (since adjoining one root gets all others, because $F(\mu_{2^{\infty}})=F$).  The sequence
\[
F=K_0\subsetneq K_1\subsetneq \ldots
\]
is the needed $2^{\infty}$-chain.
\end{proof}

The hypotheses of Proposition \ref{Prop:CpStartspInftyChain} can be stated more succinctly, without breaking into even and odd cases, by asserting that $p\nmid [F(\mu_{p^{\infty}}):F]$.  We leave this simplification for the interested reader to prove.

Another situation where $p$-chains abound is when a field is imperfect.

\begin{prop}\label{Prop:Insep}
Let $F$ be a field of characteristic $p\in \mathbb{P}$.  The following are equivalent:
\begin{itemize}
\item[\textup{(1)}] Every finite extension $K$ of $F$ has an inseparable $p$-chain.
\item[\textup{(2)}] $F$ has an inseparable $p$-chain.
\item[\textup{(3)}] $F$ is not perfect.
\end{itemize}
When these equivalent conditions hold, any inseparable extension of $K$ of degree $p$ starts an inseparable $p$-chain, and $N_{\{p\}}\cdot S(F)=S(F)$.  Thus, $N_{\{p\}}\subseteq S(F)$ and equality can occur.  Moreover, if $L$ is the perfect closure of $F$ in $\overline{F}$, then $S(L)$ matches the set of degrees of finite separable extensions of $F$, and $N_{\{p\}}\cdot S(L)=S(F)$.
\end{prop}
\begin{proof}
In this proof we only work with subfields of $\overline{F}$, without loss of generality.  The implications $(1)\Rightarrow (3)$ and $(2)\Rightarrow (3)$ are both immediate.

$(3)\Rightarrow (2)$: Assuming $F$ is not perfect, there exists some $a\in F\setminus F^p$.  Taking $K_n:=F(a^{1/p^n})$ for each $n\in \Z_{\geq 0}$ gives an inseparable $p$-chain for $F$.

$(2)\Rightarrow (1)$: Let $K/F$ be finite.  By $(2)\Rightarrow(3)$, we know $F$ is not perfect, so fix $a$ and $p$ as above.  Fixing the minimal integer $m\geq 1$ such that $a^{1/p^m}\notin K$, we have the inseparable $p$-chain
\[
K\subsetneq K(a^{1/p^{m}})\subsetneq K(a^{1/p^{m+1}})\subsetneq \ldots
\]
as needed.

The sentence following the three equivalent conditions is immediate.  To see that we can have equality $N_{\{p\}}=S(F)$ when $F$ is not perfect, just take $F$ to be a separable closure of $\F_p(x)$.

Now, let $L$ be the perfect closure of $F$, which is obtained by a purely inseparable extension (via closing $F$ under $p$th roots).  Let $K/F$ be a finite separable extension, and let $K'$ be its Galois closure.  Lemma \ref{Lemma:NaturalIrrational} tells us that $LK'/L$ is Galois, with $\Gal(LK'/L)\cong \Gal(K'/F)$.  By the Galois correspondence for subfields, we see that $\deg(K/F)\in S(L)$.

Conversely, suppose that $n\in S(L)$.  Fix an extension $M/L$ of degree $n$.  Since $L$ is perfect, $M/L$ is separable, so we can write $M=L(\alpha)$ for some $\alpha\in \overline{F}$.  Letting $K$ be the field obtained by adjoining $\alpha$ and the coefficients of $m_{\alpha,L}(x)$ to $F$, then $K/F$ is finite.  Further, the separable degree of this extension is exactly $\deg(m_{\alpha,L}(x))=n$.  Recall that any finite extension, such as $K/F$, is a separable extension $K_{s}/F$ followed by a purely inseparable extension $K/K_{s}$.  Thus, $K_{s}/F$ is a separable extension of degree $n$.

We have thus shown that $S(L)$ matches the set of degrees of the finite separable extensions of $F$.  The equality $N_{\{p\}}\cdot S(L)=S(F)$ immediately follows from the fact used near the end of the previous paragraph.
\end{proof}

Surprisingly, Proposition \ref{Prop:Insep} allows one to reduce the study of degree sets on arbitrary fields to working with just perfect fields.  We will not make use of this reduction, but we state the result as it may be of independent interest.

\begin{cor}\label{Cor:InsepToSep}
For each field $F$, there exists a perfect field $M$ such that $S(F)=S(M)$.
\end{cor}
\begin{proof}
We immediately reduce to the case when $F$ is not perfect, say of characteristic $p\in \mathbb{P}$.

Take $\Gamma:=\Z(\mathbb{P}\setminus \{p\})^{-1}$, and consider the field $K:=F((x^{\Gamma}))$.  As shown in the proof of Proposition \ref{Prop:ExtendingDegreeSets}, we have $S(K)=N_{\{p\}}\cdot S(F)$.  Also, $N_{\{p\}}\cdot S(F)=S(F)$ by Proposition \ref{Prop:Insep}, so $S(K)=S(F)$.  We will hereafter focus all our attention on $K$.

It is well-known that $K$ has no root of the separable polynomial
\[
f(t):=t^p-t-x^{-1}\in K[t]
\]
since the roots of $f(t)$ in the extension field $F((x^{\Q}))$ are the $\F_p$-translations of the series $x^{-1/p}+x^{-1/p^2}+\cdots$.  Thus, $K$ has a cyclic Galois extension of degree $p$.  When $p\neq 2$, then by Theorem \ref{Thm:Whaples} the separable degrees in $S(K)$ are closed under multiplication by $p$.  The same fact is true when $p=2$ by Proposition \ref{Prop:Sep2Chain}.

Any finite extension of $K$ is a separable extension followed by some $p$-power inseparable extension.  By what was said in the previous paragraph, every member of $S(K)$ is the degree of a separable extension.

Taking $M$ to be the perfect closure of $K$, then $S(M)=S(K)$ by Proposition \ref{Prop:Insep}.
\end{proof}

\section{Impact of Galois groups on degree sets}

Given a finite separable extension $K/F$, it is contained in a Galois closure $L/F$, say with Galois group $G$.  By the Galois correspondence, we know that $[G:H]\in S(F)$ for each subgroup $H\leq G$.  Surprisingly, we can guarantee many more degrees belong to $S(F)$ just from knowing the prime factorization of $|G|$.

\begin{thm}\label{Thm:OddMultipleRequired}
For every finite Galois extension of fields $L/F$, if $P$ is the set of odd prime divisors of $[L:F]$, then $[L:F]\cdot N_P\subseteq S(F)$.  Moreover, if $4\mid [L:F]$, then the word ``odd'' may be removed.
\end{thm}
\begin{proof}
We will prove the much stronger result that every finite extension of $L$ has a (cyclic Galois) extension of degree $p$ for each $p\in P$.  Assuming this, then after taking compositums, we see that $N_P\subseteq S(L)$.  Hence, $[L:F]\cdot N_P\subseteq S(F)$.

Now we show the stronger claim.  Fix $p\in P$.  By Cauchy's theorem, $\Gal(L/F)$ has an element of order $p$.  Let $K$ be the fixed field of such an element, so $L/K$ is Galois, with Galois group isomorphic to $C_p$.  Theorem \ref{Thm:Whaples} yields the needed conclusion when $p\neq 2$.  When $p=2$ and $4\mid [L:F]$, we note that $K$ is not Euclidean by Proposition \ref{Prop:DisallowEuclidean}, since it has a subfield of even index (namely $F$).  Lemma \ref{Lemma:Euclidean2} now gives the needed conclusion.
\end{proof}

Theorem \ref{Thm:OddMultipleRequired} describes an important behavior of $S(F)$ with regards to its large, highly divisible elements.  There is a very different behavior that happens for small degrees, which is connected to the ``digging holes'' construction mentioned in the introduction.  Much of the remainder of this section will be devoted to exploring this construction from a new perspective.

We begin by recalling some terminology from order theory.  In a partially ordered set with a least element, the \emph{atoms} are the minimal elements strictly above that least element.  This motivates the following terminology.

\begin{definition}
An extension of fields $K/F$ is \emph{atomic} when $F\neq K$ and there is no strictly intermediate field $F\subsetneq L\subsetneq K$.
\end{definition}

If $K/F$ is atomic, then $K=F(\alpha)$ for each $\alpha\in K\setminus F$.  Using this, it is easy to show that an atomic extension is of finite degree (hence is algebraic) and is simple.  Any prime degree extension is atomic.  The converse is false, for the field of real constructible numbers $\Q_{\rm cons}$ has a degree $4$ extension with no strictly intermediate field, as mentioned previously.

Let us now connect atomic extensions to digging holes.  Start by fixing an algebraically closed field $\Omega$.  Letting $F_0$ be the prime subfield of $\Omega$, also fix a subset $S\subseteq \Omega\setminus F_0$.  We dig $S$ out of $\Omega$ by passing to a subfield $F\subseteq \Omega$ maximal with respect to avoiding $S$.  Of course, every field $F$ occurs this way; just take $\Omega=\overline{F}$ and take $S=\overline{F}\setminus F$.

To reach $F$, taking $\Omega=\overline{F}$ is optimal (up to isomorphism), but taking $S=\overline{F}\setminus F$ is not generally a minimal hole to reach $F$.  We can dig out only necessary elements as follows.  Suppose $S\subseteq \overline{F}\setminus F$ is any collection such that $F$ is a maximal subfield of $\overline{F}$ avoiding $S$.  Then for each atomic extension $K/F$ in $\overline{F}$, the maximality condition allows us to fix an element $\alpha_K\in S\cap (K\setminus F)$.  Conversely, suppose a subset $S\subseteq \overline{F}\setminus F$ contains an element $\alpha_K\in K\setminus F$ for each atomic extension $K/F$ (in $\overline{F}$).  Any proper extension of $F$ in $\overline{F}$ contains an atomic extension of $F$, hence intersects $S$.  Thus, $F$ is maximal with respect to avoiding $S$.

In summary, to dig to $F$ using a minimal hole in $\overline{F}\setminus F$, then for each of the atomic extensions $K/F$ in $\overline{F}$ take exactly one element from $K\setminus F$.

We now turn to studying atomic extensions from a different angle.  Interestingly, the atomic extensions that are separable have a description in terms of Galois groups.

\begin{lemma}
An extension of fields $K/F$ is atomic and separable if and only if $K$ is the fixed field of some maximal \textup{(}closed\textup{)} subgroup of some Galois group over $F$.  Moreover, the Galois group can be forced to be finite.
\end{lemma}
\begin{proof}
$(\Leftarrow)$: Let $L/F$ be a Galois extension, and assume $K$ is the fixed field of a maximal closed subgroup of $\Gal(L/F)$.  Then $K/F$ is separable, being a subextension of $L/F$.  By the duality in the Galois correspondence, maximal elements in the poset of closed subgroups correspond to atomic elements in the poset of field extensions.  Thus, $K/F$ is atomic.

$(\Rightarrow)$: Assume $K/F$ is atomic and separable.  Let $L/F$ be its Galois closure.  By the Galois correspondence, $K$ is a fixed field of a subgroup of $L/F$.  By the poset duality, that subgroup is maximal.

The final sentence immediately follows, since atomic extensions are finite and the Galois closure of a finite separable extension is still finite.
\end{proof}

It will be convenient for us to cleanly sweep all the information contained in all atomic extensions into a single piece of data.  We do that as follows.

\begin{definition}
The \emph{tidy core} of a field $F$ in some algebraic closure $\overline{F}$ is the compositum of all atomic extensions of $F$ in $\overline{F}$, denoted $F_t$.
\end{definition}

The notation $F_t$ for a tidy core for $F$ hides the fact that it is only defined up to a choice of algebraic closure.  However, this will cause us no serious problems, just as defining ``the separable closure'' of a field causes no problems.  Moreover, tidy cores satisfy a strong form of invariance.

\begin{lemma}\label{Lemma:TidyCoreInv}
For any field isomorphism $\varphi\colon F\to F'$, if $\psi\colon \overline{F}\to \overline{F'}$ is an extension of $\varphi$ to an isomorphism of algebraic closures, then $\psi$ restricts to an isomorphism $F_t\to F_t'$.
\end{lemma}
\begin{proof}
The isomorphism $\psi$ induces a lattice isomorphism between the lattices of intermediate fields for $\overline{F}/F$ and for $\overline{F'}/F'$.  Atoms are preserved, as are their joins.  The join of all atoms in such a lattice is the tidy core of the base field.
\end{proof}

We will often work with extensions of tidy cores, and so we make the following definition.

\begin{definition}\label{Def:Tidy}
An algebraic extension of fields $K/F$ is \emph{tidy} when $K$ contains some tidy core of $F$ as a subfield.
\end{definition}

If $K/F$ is tidy, and $\overline{F}$ happens to be an algebraic closure of $F$ containing $K$, then by an easy application of Lemma \ref{Lemma:TidyCoreInv} we know $K$ must contain the (unique) tidy core of $F$ in $\overline{F}$.  In particular, since $K/F$ is algebraic, then $\overline{K}$ is an algebraic closure of $F$ containing $K$, and so in Definition \ref{Def:Tidy} we could have just used the (unique) tidy core of $F$ in $\overline{K}$.

Consequently, tidiness of an algebraic extension $K/F$ means
\begin{equation}\label{Eq:Tidy}
L\cap K\neq F \text{ holds for any proper intermediate field } F\subsetneq L\subseteq \overline{K}.
\end{equation}
\begin{proof}[Proof sketch]
Let $L$ be a field such that $F\subsetneq L\subseteq \overline{K}$.  As $L$ is proper and algebraic over $F$, it contains some atomic extension of $F$.  However, $K$ also contains that extension from tidiness, so $L\cap K\supsetneq F$.

Conversely, if $K/F$ is not tidy, then taking $L$ to be an atomic extension of $F$ (in the algebraic closure $\overline{K}$) not contained in $K$, we find $L\cap K=F$.
\end{proof}

The condition \eqref{Eq:Tidy} is quite convenient to work with, especially (as we shall see shortly) in connection with the theorem on natural irrationalities, Lemma \ref{Lemma:NaturalIrrational}.

We are most interested in tidy extensions that are separable, in which case we can say much more.

\begin{lemma}\label{Lemma:TidySepGal}
A tidy extension of fields $K/F$ is separable if and only if $F$ is perfect.  When $F$ is perfect, $F_t/F$ is Galois.
\end{lemma}
\begin{proof}
If $F$ is not perfect, then $F$ has an inseparable extension of some prime degree $p\in \mathbb{P}$.  Every extension of prime degree is atomic, so the tidy extension $K/F$ cannot be separable.

Conversely, assume $F$ is perfect.  Then every algebraic extension is separable (whether tidy or not).  Given a tidy extension $K/F$, let $L/F$ be its Galois closure, say with Galois group $G$.  The fixed fields of the maximal (closed) subgroups of $G$ are exactly the atomic extensions of $F$ (say, in an algebraic closure of $L$).  No atomic extensions are missed, by tidiness.

Recall that the Frattini subgroup of a group $G$, denoted $\Phi(G)$, is the intersection of all the maximal subgroups of $G$.  (When $G$ is a profinite group, we instead use the intersection of the maximal closed subgroups.  In practice, we will focus on the case when $G$ is finite, so this distinction is not important.)  Thus, in our case when $G=\Gal(L/F)$, the fixed field of $\Phi(G)$ is exactly $F_t$.  As the Frattini subgroup is characteristic, hence normal, $F_t/F$ is Galois.
\end{proof}

For any tidy Galois extension $K/F$, the tidy core $F_t$ is the fixed field of the Frattini subgroup of $\Gal(K/F)$.  Following terminology in the literature, one may say $\Gal(K/F)$ is a \emph{Frattini cover} of $\Gal(F_t/F)$.  The ideas inherent in the proof of Lemma \ref{Lemma:TidyCoreInv}, and later results, could instead be developed using the theory of such covers; see \cite{FriedJarden}.
Pleasantly, the Galois groups for tidy extensions are not much different than for arbitrary extensions.

\begin{lemma}\label{Lemma:GaloisTidy}
If a group occurs as a Galois group, then \textup{(}up to a continuous isomorphism\textup{)} it occurs as the Galois group of a tidy extension.  Moreover, if $G$ is finite, we may assume the base field is not Euclidean.
\end{lemma}
\begin{proof}
Let $K/F$ be Galois, with Galois group $G$.  Throughout, we work in $\overline{F}$, without loss of generality.  Consider the set of fields
\[
\mathscr{S}_{K/F}:=\{L \, :\, F\subseteq L\subseteq \overline{F}\text{ and }L\cap K=F\}.
\]
This set is nonempty, as it includes $F$.  By a standard Zorn's lemma argument, it has a maximal element; fix one and call it $M$.  By Lemma \ref{Lemma:NaturalIrrational}, the extension $KM/M$ is Galois, with Galois group isomorphic to $G$.

For any intermediate field $M\subsetneq N\subseteq \overline{F}$ we have $N\cap K\neq F$, from the maximality of $M$.  Thus,
\[
(N\cap KM)\cap K=N\cap K\neq F=M\cap K,
\]
and so $N\cap KM\neq M$.  Thus, $KM/M$ is tidy by \eqref{Eq:Tidy}.

For the final sentence, let $G$ be a finite group.  Treat $G$ as a subgroup of $S_n$, for some integer $n\geq 1$.  Recall that $\Gal(\C(x_1,\ldots, x_n)/\C(s_1,\ldots, s_n))\cong S_n$, where $x_1,\ldots, x_n$ are independent indeterminates, and $s_1,\ldots, s_n$ are the elementary symmetric polynomials in those indeterminates.  Thus, $G$ is isomorphic to $\Gal(\C(x_1,\ldots, x_n)/E)$ for an intermediate field $E$.  Since $\sqrt{-1}\in E$, we know $E$ is not Euclidean.
\end{proof}

Although the Galois groups for tidy extensions are not different from arbitrary extensions, we can use tidy extensions to construct examples of fields with limited degree sets.  In particular, we can disallow many ``irrelevant'' primes.

\begin{thm}\label{Thm:DisallowNonEssentialPrimes}
Let $G$ be a finite group, and let $K/F$ be a tidy Galois extension of fields such that $\Gal(K/F)\cong G$.
\begin{itemize}
\item[\textup{(1)}] For each $n\in S(F)\setminus\{1\}$, there is a maximal subgroup $H\leq G$ \textup{(}depending on $n$\textup{)} such that $[G:H]$ divides $n$.
\item[\textup{(2)}] $S(F)\subseteq N_{P}$, where $P$ is the set of prime divisors of $|G|$.
\item[\textup{(3)}] The premises of the theorem are never vacuous.
\end{itemize}
\end{thm}
\begin{proof}
Throughout we work in $\overline{K}$, without loss of generality.

(1) Fix a finite extension $L/F$ of degree $n>1$.  From the tidy hypothesis, $L\cap K\neq F$.  Let $G'$ be the proper subgroup of $G$ fixing $L\cap K$.  Let $H$ be any maximal subgroup of $G$ containing $G'$.  Then $[G:H]$ divides $[G:G']=\deg((L\cap K)/F)$, which divides $\deg(L/F)=n$.

(2) Let $p\in \mathbb{P}\setminus P$, and assume by way of contradiction that $p$ divides $\deg(L/F)$ for some field extension $L/F$ of finite degree.  After passing to a Galois closure, and taking a compositum with $K$, we may assume $L/F$ is Galois and $K\subseteq L$.

For notational ease, take $G^{\ast}:=\Gal(L/F)$, and let $N$ be the normal subgroup whose fixed field is $K$.  Thus, $G^{\ast}$ is an extension of $G$ by $N$.

Now, since $K/F$ is tidy, the atomic extensions of $F$ in $L$ are also in $K$.  Equivalently, the fixed fields of the maximal subgroups of $G^{\ast}$ match those of $\Gal(K/F)\cong G$. Hence $N\leq \Phi(G^{\ast})$, where $\Phi(G^{\ast})$ is the Frattini subgroup.

The Frattini subgroup of any finite group is nilpotent, hence a direct product of its Sylow subgroups.  Consequently, letting $P$ be the $p$-Sylow subgroup of $\Phi(G^{\ast})$, then $P \trianglelefteq G^{\ast}$.  Note that $P$ is not the trivial group, since $p$ divides $|N|$.  On the other hand $p$ does not divide $|G^{\ast}|/|P|$.  Thus, by the Schur-Zassenhaus theorem, $G^{\ast}$ has a maximal subgroup of index equal to a power of $p$.  Using Galois correspondence this contradicts (1), since $p$ does not divide $|G|$.

(3) It is well known that every finite group occurs (up to isomorphism) as a Galois group.  We are then done by Lemma \ref{Lemma:GaloisTidy}.
\end{proof}

\begin{cor}
There exists a field $F$ that is not algebraically closed, and yet $S(F)$ contains no prime powers.
\end{cor}
\begin{proof}
The indices of the maximal subgroups of $A_6$ are $6$, $10$, and $15$.  Now use parts (1) and (3) of Theorem \ref{Thm:DisallowNonEssentialPrimes}.
\end{proof}

We end this section by describing a useful group-theoretic fact together with a simple application.

\begin{lemma}\label{Lemma:GroupExt}
For each finite group $G$ and each $p\in \mathbb{P}$, if $G$ has a normal Sylow $p$-subgroup $P$, and if $G/P$ is abelian with exponent dividing $p-1$, then $G$ has a subgroup of every size allowed by Lagrange's theorem.
\end{lemma}
\begin{proof}
This was first proved by Pinnock \cite{Pinnock}*{Theorem 4.2 and Proposition 4.4}.
\end{proof}

Our main application of this lemma concerns roots of unity.

\begin{cor}\label{Cor:RootsOfUnity}
Let $F$ be a field, let $p\in \mathbb{P}\setminus\{2\}$, and let $\mu_p$ denote the group of $p$th roots of unity in $\overline{F}$.  If $F(\mu_p)$ has a $C_p$-extension, then $N_{\{p\}}\cdot S(F)= S(F)$.

When $p=2$, the same result holds when $F$ is not Euclidean.
\end{cor}
\begin{proof}
Let $K/F$ be an arbitrary finite extension in $\overline{F}$.  Then $K(\mu_p)/F(\mu_p)$ is also finite.  By Theorem \ref{Thm:Whaples} (or Proposition \ref{Prop:Sep2Chain} when $p=2$ and $F$ is not Euclidean), $K(\mu_p)$ has a $C_p$-extension $L$.  Let $M$ be the Galois closure of $L/K$, so $\deg(M/K(\mu_p))=p^n$ for some $n\in \Z_{\geq 1}$.  Note that $G:=\Gal(M/K)$ is a group of order $kp^n$ where $k$ divides $p-1$.

The hypotheses of Lemma \ref{Lemma:GroupExt} hold for $G$.  So, there is a subgroup of $G$ of index $p$, and its fixed field will have degree $p$ over $K$.  Lemma \ref{Lemma:pChain} gives us the final conclusion.
\end{proof}

\section{The very small cases}\label{Section:DealWith3}

We are now ready to consider what happens when small integers belong to the degree set $S(F)$ of a field $F$.  By ``small'' we mean elements of $\{1,2,3\}$.

The inclusion $N_{\emptyset}=\{1\}\subseteq S(F)$ is always true.  On the other hand, equality occurs if and only if $F$ is algebraically closed.

Next, suppose $2\in S(F)$.  In other words, $M_{\emptyset}=\{1,2\}\subseteq S(F)$.  Equality is a real possibility (pun intended), but quite rare in light of Lemma \ref{Lemma:Euclidean2}.  As already mentioned, there are many situations where $2\in S(F)$ automatically forces $N_{\{2\}}\subseteq S(F)$, which holds in particular if $F$ is not Euclidean.

We are now ready to move to the first nontrivial situation.

\begin{lemma}\label{Lemma:3Persists}
If $F$ is a field with $3\in S(F)$, then $3\in S(K)$ for every finite extension $K/F$.
\end{lemma}
\begin{proof}
If $F$ has a $C_3$-extension, this follows from Theorem \ref{Thm:Whaples}.  If $F$ has an inseparable extension of degree $3$, instead use Proposition \ref{Prop:Insep}.  We are thus reduced to the case that $F$ has a separable, non-Galois extension $L/F$ of degree $3$.  There is then a quadratic extension $L'/F$ such that $LL'/F$ is Galois.

Let $K/F$ be a finite extension.  Note that $KL'/L'$ is also finite, and that $L'$ has a $C_3$-extension $LL'$.  Theorem \ref{Thm:Whaples} says $KL'$ has a $C_3$-extension $M$.  The Galois closure of $M/K$ is a group of order either $2\cdot 3^n$ or $3^n$ (for some $n\in \Z_{\geq 1}$).  By Lemma \ref{Lemma:GroupExt}, there is a subgroup of index $3$.  Its fixed field will be a degree $3$ extension of $K$.
\end{proof}

\begin{thm}\label{Thm:Main3}
Let $F$ be a field.
\begin{itemize}
\item If $3\in S(F)$ then $N_{\{3\}}\subseteq S(F)$.
\item If $2,3\in S(F)$, then $M_{\{3\}}\subseteq S(F)$.
\end{itemize}
In both cases equality can occur.
\end{thm}
\begin{proof}
The inclusions follow from Lemma \ref{Lemma:3Persists} together with Lemma \ref{Lemma:pChain}.  Equality can occur by Corollary \ref{Cor:BasicDegreeSets}.
\end{proof}

Assuming $2,3\in S(F)$, an equality $M_{\{3\}}= S(F)$ can only hold when $F$ is Euclidean.  Otherwise, Lemma \ref{Lemma:Euclidean2} yields $N_{\{2,3\}}\subseteq S(F)$.  Even when $F$ may be Euclidean, the stronger inclusion can still hold true, such as in the following situation.

\begin{prop}\label{Prop:CubicWith2}
If a field $F$ has a $C_3$-extension and $2\in S(F)$, then $N_{\{2,3\}}\subseteq S(F)$ and equality can occur.
\end{prop}
\begin{proof}
Equality can occur from the example in Corollary \ref{Cor:BasicDegreeSets}.

To prove the inclusion, we quickly reduce to the case that $F$ is Euclidean.  Let $F\subseteq K\subseteq \overline{F}$ with $K/F$ a degree $3$ Galois extension.  Note that $K$ is not Euclidean, by Proposition \ref{Prop:DisallowEuclidean}.  Write $K=F(\alpha)$ for some $\alpha\in \overline{F}$.  Write the three roots of $m_{\alpha,F}(x)$ as $\alpha,\beta,\gamma\in K$.

By the work of Artin and Schreier, $F$ is a subfield of a ``real closure'' $L\subseteq \overline{F}$ since $F$ is Euclidean.  The cubic polynomial $m_{\alpha,F}(x)\in F[x]$ thus has a root in $L$, and so $K\subseteq L$.  Consequently, $K$ has a field ordering $<$, induced by restricting the ordering from $L$.  As $K$ is not Euclidean, there is some positive element in $K$ that is not a square.  We may as well take that element to be $\alpha$ (since positive elements of $F$ are squares), and so in particular $\sqrt{\alpha}\notin K$.

Since $N_{K/F}(-\alpha)=-N_{K/F}(\alpha)$, then after replacing $\alpha$ by $-\alpha$ if necessary (which may temporarily remove the assumption that $\alpha>0$, but does not negate the fact that $\sqrt{\alpha}\notin K$), we may assume $N_{K/F}(\alpha)>0$.  Consequently, not all of $\alpha,\beta,\gamma$ are negative in $(K,<)$; so up to renaming, we recover the fact that $\alpha>0$.

Consider the field $A:=F(\sqrt{\alpha},\sqrt{\beta},\sqrt{\gamma})$, which is Galois over $F$, being the splitting field of $m_{\alpha,F}(x^2)$.  Note that
\[
\sqrt{\gamma}=\pm \frac{\sqrt{N_{K/F}(\alpha)}}{\sqrt{\alpha}\sqrt{\beta}}\in F(\sqrt{\alpha},\sqrt{\beta}).
\]
Thus, the extension $A/F$ has degree $6$ or $12$.

Suppose, by way of contradiction, that $\deg(A/F)=6$.  Then $A=F(\sqrt{\alpha})$ is formally real, since $\alpha>0$.  By Galois theory, $F$ has a quadratic extension contained in $A$, which is thus formally real (being a subfield of $A$), contradicting the fact that $F$ is Euclidean.

We thus know that $\deg(A/F)=12$.  Let $B$ be the fixed field of a Sylow $3$-subgroup, so that $\deg(B/F)=4$.  The field $B$ is not Euclidean by Proposition \ref{Prop:DisallowEuclidean}.  Next, note that $F(\sqrt{-1})\nsubseteq B$, since $F(\sqrt{-1})$ has no quadratic extension (again using the fact that $F$ is Euclidean).  Thus, $\sqrt{-1}\notin B$, so $B$ has a degree $2$ extension.  Lemma \ref{Lemma:Euclidean2} yields $N_{\{2\}}\subseteq S(B)$, and hence $N_{\{2,3\}}\subseteq S(B)$ since $B$ has a cubic extension.  This means that $4 N_{\{2,3\}}\subseteq S(F)$, but we also already have $M_{\{3\}}\subseteq S(F)$.  Putting this together, $N_{\{2,3\}}\subseteq S(F)$ as desired.
\end{proof}

\section{The middle case}

In this section, we will fully describe possibilities for $S(F)$ when $4\in S(F)$.  Before handling that situation, we investigate $C_3$-extensions a little further.  Here, and in the next section, we will need to take advantage of a theorem of Merkurjev and Suslin from \cite{MerkSus}.  (For an English translation of this result see \cite{MerkSusEnglish}, for another exposition see \cite{Kallen}, and for a textbook reference see \cite{GilleSz}*{Theorem 8.6.5}.)  This leads to the following extension lemma.

\begin{lemma}\label{Lemma:MSinAction}
Let $F$ be a field and $p\in \Z_{>0}$ be a prime.  Assume that $F$ contains the group $\mu_p\subseteq \overline{F}$ of $p$th roots of unity and that $F$ has no $C_p$-extension.  If a finite group $A$ is isomorphic to the Galois group of a Galois extension $L/F$, and if $B$ is a nonsplit central extension of $A$ by $C_p$, then $B$ is isomorphic to the Galois group of a Galois extension $M/F$ with $L\subseteq M$.
\end{lemma}
\begin{proof}
Let $G_F$ denote the absolute Galois group over $F$.  Also let $1\to C_p\to B\xrightarrow{\pi} A\to 1$ be the short-exact sequence describing $B$ as an extension.

We have a (continuous) surjection $\varphi\colon G_F\to A$.  Our goal is to show that this lifts to a surjection $\psi\colon G_F\to B$.  To do so, we follow an argument motivated by an answer of user491858 to a question found at MathOverflow \cite{MRAnswer}.

By \cite{NSW}*{Proposition 3.5.9} and the preceding exact sequence, it suffices to show that $H^2(G_F,C_p)=0$.  There are two main cases.

{\bf Case 1}: First, suppose that the characteristic of $F$ is not $p$.  Then $C_p\cong \F_p\cong \mu_p$, not only as groups but also as $G_F$-modules (all being trivial, since $C_p$ is central in $B$ and $\mu_p\subseteq F$).  By a theorem of Merkurjev and Suslin \cite{GilleSz}*{Theorem 8.6.5}, $H^2(G_F,\mu_p^{\otimes 2})$ is generated by the cup product of classes in $H^1(G_F,\mu_p)$.  Yet $F$ has no $C_p$-extension, and so by Kummer theory $H^1(G_F,\mu_p)\cong F^{\times}/(F^{\times})^p\cong \Hom_{\rm cont}(G_F, C_p)=0$.  Hence $0=H^2(G_F,\mu_p^{\otimes 2})\cong H^2(G_F,\mu_p)\cong H^2(G_F,C_p)$.

{\bf Case 2}: Assume the characteristic of $F$ is $p$.  By \cite{GilleSz}*{Proposition 6.1.10} the $p$-cohomological dimension of $F$ is at most $1$.  Thus, $H^2(G_F,C_p)=0$.  (This case does not need the other hypotheses on $F$, and needs only that $C_p$ is a finite, $p$-primary $G_F$-module.)
\end{proof}

\begin{thm}\label{Thm:C3FollowedByCp}
Let $F\subseteq K\subseteq L$ be fields.  Assume $K/F$ is Galois with $\Gal(K/F)\cong C_3$.  Assume $L/K$ is Galois with $\Gal(L/K)\cong C_p$ for some $p\in \mathbb{P}\setminus\{3\}$.  Then
\[
N_{\{3,p\}}\setminus \{p\} \subseteq S(F)
\]
and equality can occur \textup{(}but only when $3\nmid p-1$\textup{)}.
\end{thm}
\begin{proof}
Note that $K$ is not Euclidean, by Proposition \ref{Prop:DisallowEuclidean}.  It has a $C_p$-extension by hypothesis, so by Theorem \ref{Thm:Whaples} (or Proposition \ref{Prop:Sep2Chain} when $p=2$) we have $N_{\{p\}}\subseteq S(K)$.  Also, $K$ has a $C_3$-extension by Theorem \ref{Thm:Whaples}.  Thus, $N_{\{3,p\}}\subseteq S(K)$, and consequently $3\cdot N_{\{3,p\}}\subseteq S(F)$.

To establish the desired inclusion, it now suffices to show that $F$ has an extension of degree $p^n$, for each integer $n\geq 2$.

Letting $M$ be the Galois closure of $L/F$, then $\Gal(M/F)$ is an extension of $C_3$ by $C_p^n$, for some $n\in \Z_{\geq 1}$.  Treating $V:=C_p^n$ as an $\F_p[C_3]$-module, then passing to a subfield of $M$ if necessary, we may assume $V$ is irreducible.  By Maschke's theorem, the isomorphism types of irreducibles are direct summands of
\begin{equation}\label{Eq:IrredFpC3}
\F_p[C_3]\cong \F_p[x]/(x^3-1)\cong \F_p[x]/(x-1)\oplus \F_p[x]/(x^2+x+1).
\end{equation}
There are two main cases.

First, suppose $3\mid p-1$.  Then $\F_p$ contains all third roots of unity, so $x^3-1$ splits.  Hence, all irreducible modules are $1$-dimensional.  The fixed field $F'$ of a Sylow $3$-subgroup of $\Gal(M/F)$ will satisfy $\deg(F'/F)=p$.  Further, $F'$ satisfies the same conditions as $F$ does.  By iterating this argument, we get $N_{\{p\}}\subseteq S(F)$, which is stronger than needed.

Second, suppose $3\nmid p-1$.  Then there are two irreducible modules, the trivial $1$-dimensional module and the $2$-dimensional complement in \eqref{Eq:IrredFpC3}.  In either case, since $\gcd(|V|,3)=1$, then the Schur-Zassenhaus theorem tells us that $\Gal(M/F)$ is uniquely the \emph{split} extension of $C_3$ by $V$.  If $V$ is the $1$-dimensional module, then $\Gal(M/F)\cong C_{3p}$, which means $F$ has a $C_p$-extension.  By the argument in the first paragraph of this proof (or using Proposition \ref{Prop:CubicWith2} when $p=2$), we then have $N_{\{p\}}\subseteq S(F)$, which is again more than we need.

Thus, we reduce to the case that $F$ has no $C_p$-extension and that $V$ must be the $2$-dimensional irreducible.  Now, $A:=\Gal(M/F)$ is isomorphic to the nontrivial semidirect product $C_p^2\rtimes C_3$.  Let $F'$ be the fixed field of a Sylow $3$-subgroup of $A$.  It suffices to show that $F'$ has a (separable) $p$-chain.  We may assume that $\mu_p\subseteq F$, by Corollary \ref{Cor:RootsOfUnity}, as long as we show the stronger claim that $F'$ has a $C_p$-extension.

Next, \cite{LS}*{Lemma 5.2(e)} tells us that $H^2(A,\F_p)\cong \F_p$.  Thus, $A$ has a nonsplit, central extension by $C_p$; fix one and call it $B$.  (One could also construct $B$, concretely with a finite presentation, as a \emph{split} extension of $C_3$ by the Heisenberg group of order $p^3$ when $p\neq 2$.)  Thus, by Lemma \ref{Lemma:MSinAction}, there is a $C_p$-extension $M'$ of $M$, with $\Gal(M'/F)\cong B$.

By degree considerations, $M'/F'$ has degree $3p$.  It is a cyclic field extension, because the Sylow $p$-subgroup $C_p$ is central.  Hence $F'$ has a $C_p$-extension, as desired.

All that remains is to show that $N_{\{3,p\}}\setminus \{p\}$ can indeed equal the degree set of a field $F$.  Appealing to Theorem \ref{Thm:DisallowNonEssentialPrimes}, it suffices to prove that the group $A=C_p^2\rtimes C_3$, which has order $3p^2$, has no index $p$ subgroup.  This is true because the action of $C_3$ on $C_p^2$ is irreducible.
\end{proof}

We are now able to completely describe what must happen when $4\in S(F)$.

\begin{thm}\label{Thm:Main4}
Let $F$ be a field.  If $4\in S(F)$, then $N_{\{2\}}\setminus\{2\}\subseteq S(F)$, but equality cannot occur because $2\in S(F)$ or $3\in S(F)$.
\begin{itemize}
\item  If $2,4\in S(F)$, then $N_{\{2\}}\subseteq S(F)$.
\item  If $3,4\in S(F)$, then $N_{\{2,3\}}\setminus\{2\}\subseteq S(F)$.
\item  If $2,3,4\in S(F)$, then $N_{\{2,3\}}\subseteq S(F)$.
\end{itemize}
In all three cases equality can occur.
\end{thm}
\begin{proof}
Fix fields $F\subseteq K\subseteq \overline{F}$ with $\deg(K/F)=4$.

First, consider the case when there is an intermediate field $F\subsetneq E\subsetneq K$.  In this case, $F$ cannot be Euclidean, since there is a quadratic extension $E$ that itself has a quadratic extension.  Thus, by Lemma \ref{Lemma:Euclidean2}, $N_{\{2\}}\subseteq S(F)$.

Hereafter, suppose that $K/F$ has no intermediate fields, and hence it is separable.  Fix $L\subseteq \overline{F}$ to be the normal closure.  Then $\Gal(L/F)$ is isomorphic to $S_4$ or $A_4$.

Consider the case when $\Gal(L/F)\cong S_4$.  By Proposition \ref{Prop:DisallowEuclidean}, $K$ is not Euclidean.  Also, $K$ has a quadratic extension, by checking the subgroup lattice of $S_4$.  By Lemma \ref{Lemma:Euclidean2}, we have $N_{\{2\}}\subseteq S(K)$.  Hence $N_{\{2\}}\subseteq S(F)$ since $F$ has a quadratic extension.

Finally, consider the case $\Gal(L/F)\cong A_4$.  Here we may appeal to Theorem \ref{Thm:C3FollowedByCp}, with $p=2$, to get $N_{\{2,3\}}\setminus\{2\}\subseteq S(F)$.  (This case can also be handled by working with square classes and the $u$-invariant \cite{LeepPreprint}.)

By collating the information from all the cases, we get the claimed inclusions.  Now, Corollary \ref{Cor:BasicDegreeSets} and Theorem \ref{Thm:C3FollowedByCp} show that equality can occur among the three bullets.
\end{proof}

\section{The final, hard case}

We finish this paper by considering when $5\in S(F)$.  If $F$ has a (purely) inseparable extension of degree $5$, then previous methods show that $N_{\{5\}}\subseteq S(F)$ and equality can occur.  For the remainder of this section, we assume $F$ is perfect and has a separable degree $5$ extension.  It suffices to consider each of the possible Galois groups of a Galois closure.  Up to isomorphism, there are five such groups, namely $C_5$ (the cyclic group of order $5$), $D_5$ (the dihedral group of order $10$), $F_5$ (the Frobenius group of order $20$), $A_5$ (the alternating group of order $60$), and $S_5$ (the symmetric group of order $120$).  We start with the easiest situation.

\begin{lemma}\label{Lemma:C5}
If a field $F$ has a $C_5$-extension, then $N_{\{5\}}\subseteq S(F)$ and equality can occur.
\end{lemma}
\begin{proof}
The containment is immediate from Theorem \ref{Thm:Whaples}, and the possibility of equality comes from Corollary \ref{Cor:BasicDegreeSets}.
\end{proof}

The next simplest group that occurs is $D_{5}$.

\begin{lemma}\label{Lemma:D5}
If $F$ has a $D_{5}$-extension, then $M_{\{5\}}\subseteq S(F)$ and equality can occur.  Additionally, if $F$ is not Euclidean, then $N_{\{2,5\}}\subseteq S(F)$ and equality can occur.
\end{lemma}
\begin{proof}
Let $L/F$ be a $D_{5}$-extension, and let $K$ be the quadratic extension of $F$ in $L$.  Note that $K$ has a $C_5$-extension, so fixing $n\in \Z_{\geq 1}$, then by Theorem \ref{Thm:Whaples} we can find an $C_{5^n}$-extension $L_n/K$.  Letting $M$ be the Galois closure of $L_n/F$, then $\Gal(M/F)$ is the extension of $C_2$ by a $5$-group of cardinality at least $5^n$.  Lemma \ref{Lemma:GroupExt} then says $F$ has a degree $5^n$ extension.  Since $n$ was arbitrary, and since $2\in S(F)$, we have $M_{\{5\}}\subseteq S(F)$.

When $F$ is not Euclidean, we can further use Proposition \ref{Prop:Sep2Chain} to get $N_{\{2\}}\subseteq S(F)$.  Taking composites with the appropriate power-of-$5$ extensions, we obtain $N_{\{2,5\}}\subseteq S(F)$.

The equality claims are immediate from previous results.
\end{proof}

The next group is the Frobenius group $F_5$ of order $20$.

\begin{cor}\label{Cor:F5}
If $F$ has a $F_5$-extension, then $N_{\{2,5\}}\subseteq S(F)$ and equality can occur.
\end{cor}
\begin{proof}
Use the same proof as Lemma \ref{Lemma:D5}, with the following two changes.  First, take $K$ to be a $C_4$-extension of $F$ (instead of a $C_2$-extension), which exists from the structure of $F_5$.  Second, note that $F$ is not Euclidean since it has a $C_4$-extension.
\end{proof}

Next, we handle the alternating group $A_5$.  To help readers, we have included a subgroup lattice (up to identifying conjugate subgroups).

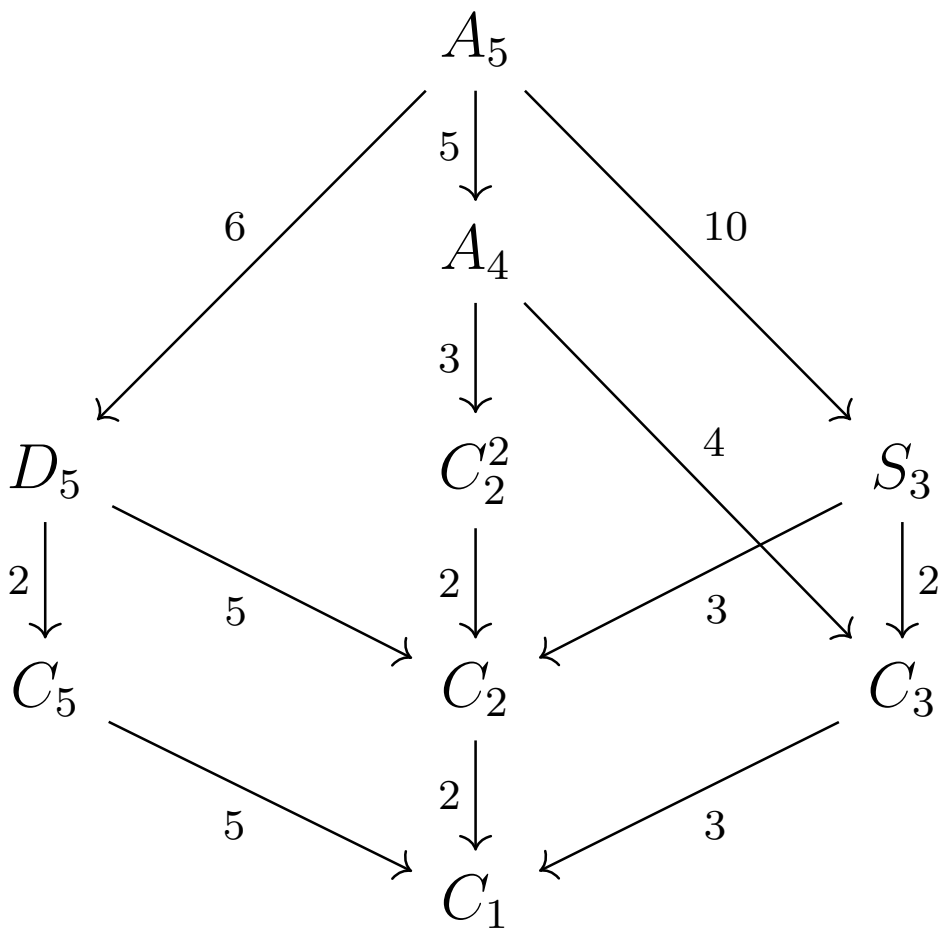
\begin{figure}[h]
\[
\begin{tikzcd}
	&& {A_5} && \\
	&& {A_4} \\
	{D_5} && {C_2^2} && {S_3} \\
	{C_5} && {C_2} && {C_3} \\
	&& {C_1}
	\arrow["5"', from=1-3, to=2-3]
	\arrow["6"', from=1-3, to=3-1]
	\arrow["10", from=1-3, to=3-5]
	\arrow["3"', from=2-3, to=3-3]
	\arrow["4", from=2-3, to=4-5]
	\arrow["2"', from=3-1, to=4-1]
	\arrow["5"', from=3-1, to=4-3]
	\arrow["2"', from=3-3, to=4-3]
	\arrow["3", from=3-5, to=4-3]
	\arrow["2", from=3-5, to=4-5]
	\arrow["5"', from=4-1, to=5-3]
	\arrow["2"', from=4-3, to=5-3]
	\arrow["3", from=4-5, to=5-3]
\end{tikzcd}
\]
{Subgroup diagram for $A_5$.}
\end{figure}

The indices of the maximal subgroups of $A_5$ are $5$, $6$, and $10$.  According to Theorem \ref{Thm:DisallowNonEssentialPrimes}, there is a field $F$ with a tidy $A_5$-extension such that
\begin{eqnarray*}
S(F) &\subseteq & \{1\}\cup 5\cdot N_{\{2,3,5\}}\cup 6\cdot N_{\{2,3,5\}}\cup 10\cdot N_{\{2,3,5\}}\\ & = & \{1\}\sqcup 5\cdot N_{\{3,5\}}\sqcup 6\cdot N_{\{2,3\}}\sqcup 10\cdot N_{\{2,3,5\}}
\end{eqnarray*}
where $\sqcup$ is the symbol for disjoint union.  As a partial reversal, we first show the following:

\begin{lemma}\label{Lemma:A5EasyPart}
If $F$ is a field with an $A_5$-extension, then $10\cdot N_{\{2,3,5\}}\subseteq S(F)$.
\end{lemma}
\begin{proof}
We already have $60\cdot N_{\{2,3,5\}}\subseteq S(F)$ by Theorem \ref{Thm:OddMultipleRequired}.  So we just need to show $10\cdot N_{\{3,5\}}\subseteq S(F)$ and $20\cdot N_{\{2,5\}}\subseteq S(F)$.

{\bf Step 1}:  We will demonstrate that $10\cdot N_{\{3,5\}}\subseteq S(F)$.

Take $L/F$ to be a Galois extension with $G:=\Gal(L/F)\cong A_5$.  There is a maximal subgroup $H\cong S_3$ of $G$ of index $10$.  Pick one, and let $K$ be its fixed field.  It now suffices to show that $N_{\{3,5\}}\subseteq S(K)$.

From the subgroup lattice of $A_5$, we note that $K$ has an extension of degree $3$.  Thus, by Lemma \ref{Lemma:3Persists}, it thus suffices to show that $N_{\{5\}}\subseteq S(K)$.  We know that $L$ has a $C_5$-extension by Whaples's result.  After passing to its Galois closure $M/F$, the Galois group is an extension of $A_5$ by $V:=C_5^m$, for some integer $m\geq 1$.  We may assume $V$ is irreducible as an $\F_5[A_5]$-module, after passing to a subfield if necessary.  A direct computation in Magma shows that there are only three irreducible modules and that $m\in \{1,3,5\}$.

In any case, another Magma computation shows that there are three irreducible $\F_5[S_3]$-modules: the trivial module, the ($1$-dimensional) sign module, and a $2$-dimensional module.  Restricting the action on $V$ to $\F_5[H]\cong \F_5[S_3]$, then $V$ decomposes (by Maschke's theorem) as a direct sum of indecomposables.  By parity considerations, there exists a $1$-dimensional summand $V'$.  Thus, there exists a degree $5$ extension $M'$ of $L$ such that $M'/K$ is Galois.  By the Schur-Zassenhaus theorem, $K$ has a degree $5$ extension $K'$.  Moreover, the Galois closure $L'/K$ of $K'$ has degree dividing $30$ (since it is contained in $M'$).  Hence $\Gal(L'/K)$ is either $C_5$ or $D_5$.  By Lemmas \ref{Lemma:C5} and \ref{Lemma:D5}, we quickly conclude that every power of $5$ occurs as a degree over $K$.

{\bf Step 2}:  We will demonstrate that $20\cdot N_{\{2,5\}}\subseteq S(F)$.

Let $L$ and $G$ be as in the previous step.  There is a subgroup $H\cong C_3$ of $G$ of index $20$.  Let $K$ be its fixed field.

First, note that $K$ is not Euclidean, since $F$ is a subfield of even index.  Also, $K$ has a quadratic extension by the proof of Theorem \ref{Thm:C3FollowedByCp} when $p=2$ (since $K$ is an intermediate field in an $A_4$-extension, inside the full $A_5$-extension $L/F$).  Thus, by Proposition \ref{Prop:Sep2Chain}, it suffices to show that $N_{\{5\}}\subseteq S(K)$.

Note that $\Gal(L/K)\cong C_3$.  Repeating the argument from the previous step, but with $\F_5[C_3]$ in place of $\F_5[S_3]$, a similar argument finishes the proof. (In fact, it is a bit easier since there are only two irreducible $\F_5[C_3]$-modules, the trivial module and a $2$-dimensional module.)
\end{proof}

Our next goal is to show that a large portion of $6\cdot N_{\{2,3\}}$ belongs to $S(F)$.

\begin{lemma}\label{Lemma:A5Power3}
If $F$ is a field with an $A_5$-extension, then
\[
6\cdot (N_{\{2,3\}}\setminus (\{3^1,3^2,3^3\}\cdot N_{\{2\}}))=6\cdot N_{\{2\}}\sqcup 6\cdot 3^4\cdot N_{\{2,3\}} \subseteq S(F).
\]
\end{lemma}
\begin{proof}
Take $L/F$ to be a Galois extension with $G:=\Gal(L/F)\cong A_5$.  There is a maximal subgroup $H\cong D_5$ of $G$ of index $6$.  Pick one, and let $K$ be its fixed field.  It now suffices to show that $N_{\{2\}}\sqcup 3^4\cdot N_{\{2,3\}}\subseteq S(K)$.

First, note that $K$ is not Euclidean since it has the subfield $F$ of even index.  Further, by considering the subgroup lattice of $A_5$, we see that $K$ has a quadratic extension $E$ in $L$.  By Proposition \ref{Prop:Sep2Chain} it now suffices to show that $3^4\cdot N_{\{3\}}\subseteq S(K)$.  For use later, we note that $E\neq K(\mu_3)$, by considering the subfield lattice for $L/F$, so $\Gal(E(\mu_3)/K)\cong C_2^2$ or $C_2$.

Theorem \ref{Thm:Whaples} tells us that $L$ has a $C_3$-extension.  As before, we can find a Galois field extension $M/F$ containing $L$ such that the Galois group is an extension of $A_5$ by $V:=C_3^m$ for some integer $m\geq 1$.  Further, we may assume $V$ is irreducible as a $\F_3[A_5]$-module.  There are three such irreducible modules (as easily computed again in Magma) with dimensions $1$, $4$, and $6$.

First consider the case when $m=1$ or $m=6$.  Note that $\Gal(L/K)\cong D_5$.  The action of $\F_3[D_5]$ on $V$ yields a $1$-dimensional irreducible summand $V'$.  Thus, $L$ has a $C_3$-extension $L'$ such that $L'/K$ is Galois.  By the Schur-Zassenhaus theorem, $K$ has a degree $3$ extension.  By Theorem \ref{Thm:Main3} we have $N_{\{3\}}\subseteq S(K)$, which is more than we need.

So, we may assume that $m=4$.  As a $D_5$-module, $V$ remains irreducible.  By the Schur-Zassenhaus theorem, $K$ has an extension $K'$ of degree $3^4$, and additionally $K'L=M$.  By Lemma \ref{Lemma:3Persists}, it now suffices to show that $K'$ has a degree $3$ extension.  By Lemma \ref{Lemma:GroupExt}, it suffices to show that $EK'(\mu_3)$ has a $C_3$-extension (since the Galois closure over $K'$ of such an extension will be a group of the form $P\rtimes C_2^2$ or $P\rtimes C_2$, with $P$ a $3$-group).  If $E(\mu_3)$ already has a $C_3$-extension, then so does $EK'(\mu_3)$ by Theorem \ref{Thm:Whaples}.  So assume $E(\mu_3)$ has no $C_3$-extension.

Another computation in Magma yields the fact that there is some (unique up to isomorphism) nonsplit central extension $B$ of $V\rtimes C_5$ by $C_3$; further, in that extension group $B$, every index $3^4$ subgroup of $B$ has a normal index $3$ subgroup.

Now, $B$ occurs as a Galois group over $E(\mu_3)$, lifting $\Gal(M(\mu_3)/E(\mu_3))\cong V\rtimes C_5$, by Lemma \ref{Lemma:MSinAction}.  Thus, from what was said at the end of the previous paragraph, since $EK'(\mu_3)/E(\mu_3)$ is a degree $81$ extension inside $M(\mu_3)$, it happens that $EK'(\mu_3)$ has a $C_3$-extension.
\end{proof}

It turns out that Lemma \ref{Lemma:A5Power3} is generally the best one could hope for.

\begin{lemma}\label{Lemma:A5Not3^3}
If $F$ is a field with a tidy $A_5$-extension, then
\[
(6\cdot\{3^1,3^2,3^3\}\cdot N_{\{2\}})\cap S(F)=\emptyset.
\]
\end{lemma}
\begin{proof}
Throughout this proof, all field extensions of $F$ will be taken in $\overline{F}$.  Let $F'$ be an extension of $F$ with $n:=\deg(F'/F)\in N_{\{2,3\}}$ and $18\mid n$.  Our goal is to show that $3^5\mid n$.  Since $n\neq 1$, we see that $F'$ contains an atomic extension $K/F$.

Take $L/F$ to be a tidy Galois extension with Galois group isomorphic to $A_5$.  Note that $L$ is the tidy core of $F$ in $\overline{F}$, so we know $K\subseteq L$.  From the subgroup lattice of $A_5$, and the fact that $5\nmid n$, we see that $\deg(K/F)=6$.  Further, from the subgroup lattice we may fix a quadratic extension $E/K$ with $E\subseteq L$.  Note that $\deg(EF'/F)$ is either $n$ or $2n$, so replacing $F'$ with $EF'$ if necessary, we may as well assume that $E\subseteq F'$.  It now suffices to show that $n':=\deg(F'/E)$ is divisible by $3^4$.

Let $M$ be the Galois closure of $LF'/F$.  Note that $P:=\Gal(M/L)$ is nilpotent, being the Frattini subgroup of $\Gal(M/F)$ by tidiness.  Since $\deg(LF'/L)\in N_{\{2,3\}}$, we see that $P$ is a $\{2,3\}$-group (there is no $5$-part).  Write $P=P_2\times P_3$, where $P_2$ is a $2$-group and $P_3$ is a $3$-group.

We have that $G:=\Gal(M/E)$ is an extension of $C_5$ by the normal nilpotent group $P$.  Let $H\leq G$ be the subgroup fixing $F'$.

Since $[G:H]=n'$ and $n'$ is not divisible by $5$, then $H$ contains a Sylow $5$-subgroup of $G$; fix one and call it $A$.  Now, since $P$ is normal in $G$ and $[G:P]=5$, we have $G=P\rtimes A$.  Letting $H':=H\cap P$, then from the second isomorphism theorem $[H:H']=[G:P]=5$, and $H' \trianglelefteq H$.  Thus, $H=H'\rtimes A$.  Write $H'=H_2'\times H_3'$ as the product of its Sylow subgroups.

Recall that the ``top'' of $P$ is the group $P/\Phi(P)\cong P_2/\Phi(P_2)\times P_3/\Phi(P_3)$.  Now consider $H'\Phi(P)$.  Both $H'$ and $\Phi(P)$ are $A$-invariant.  Thus, $W:=H_3'\Phi(P_3)/\Phi(P_3)$ is an $\F_3[A]$-invariant submodule of $V:=P_3/\Phi(P_3)$.

Note that $\Gal(M/F)$ is an extension of $A_5$ by $P$, with $P=\Phi(\Gal(M/F))$.  It turns out that $V=P_3/\Phi(P_3)$ must be the (unique up to isomorphism) irreducible $4$-dimensional $\F_3[A_5]$-module.  To see this, first note that Semmen showed in \cite{Semmen}*{Example 5.5} that the top of the $3$-part for the \emph{universal} Frattini cover of $A_5$ is exactly $V$.  Any other Frattini cover is a quotient of the universal one, and so if the $3$-part is nontrivial, the top is still $V$.  (Alternatively, one can check that $H^2(A_5,T)=0$ when $T$ is the $1$-dimensional or $6$-dimensional irreducible.  So no other irreducible module can show up in the top.  Maschke's theorem doesn't quite apply, since $3$ divides the order of $A_5$, but further arguments can help us reduce to these $H^2$ computations.)  The action of $C_5\cong A$ on $V$ remains irreducible.  Thus, either $W=V$ or $W=0$.

First, consider the case when $W=0$.  This means that $H_3'\leq \Phi(P_3)$.  Hence,
\[
n'=[G:H]=[P:H']=[P_2:H_2']\cdot [P_3:H_3']
\]
is divisible by $[P_3:\Phi(P_3)]=3^4$, as needed.

Thus, we reduce to the (ultimately contradictory) case when $W=V$.  This means $P_3=H_3'\cdot \Phi(P_3)$.  As is well-known, the Frattini subgroup consists of non-generators (i.e., elements that can be removed from any generating set), so $P_3=H_3'$.  This contradicts the fact that $n'=[G:H]=[P:H']$ is divisible by $3$.
\end{proof}

Next, we show that a large portion of $5\cdot N_{\{3,5\}}$ must belong to $S(F)$.  Our proof is very close to that of Lemma \ref{Lemma:A5Power3}.

\begin{lemma}\label{Lemma:A5Easy15}
If $F$ is a field with an $A_5$-extension, then
\[
15\cdot N_{\{3,5\}}\subseteq S(F).
\]
\end{lemma}
\begin{proof}
Take $L/F$ to be a Galois extension with $G:=\Gal(L/F)\cong A_5$.  There is a subgroup of $G$ of index $15$.  Pick one, and let $K$ be its fixed field.  It now suffices to show that $N_{\{3,5\}}\subseteq S(K)$.  For use later, note that $\Gal(L/K)\cong C_2^2$ has exponent $2$.

Note that $K$ has an index $3$ subfield, and so its degree set is invariant under multiplication by $3$ from Lemma \ref{Lemma:3Persists}.  So it now suffices to show that $N_{\{5\}}\subseteq S(K)$.

(We now mirror an argument used in the proof of Lemma \ref{Lemma:D5}.)  By Theorem \ref{Thm:Whaples}, the field $L$ has a $C_{5^n}$-extension $L_n$, for each integer $n\geq 1$.  The Galois closure of $L_n/K$ is an extension of $C_2^2$ by a large $5$-group (of cardinality at least $5^n$).  By Lemma \ref{Lemma:GroupExt}, we have $N_{\{5\}}\subseteq S(K)$.
\end{proof}

Finally, we handle the extensions of $F$ that are pure powers of $5$.

\begin{lemma}\label{Lemma:A5Power5}
If $F$ is a field with an $A_5$-extension, then
\[
5\cdot (N_{\{5\}}\setminus \{5^1,5^2\})=\{5\}\sqcup 5^4\cdot N_{\{5\}}\subseteq S(F).
\]
\end{lemma}
\begin{proof}
Take $L/F$ to be a Galois extension with $G:=\Gal(L/F)\cong A_5$.  There is a maximal subgroup of $G$ of index $5$.  Pick one, and let $K$ be its fixed field.  It now suffices to show that $5^3\cdot N_{\{5\}}\subseteq S(K)$.

Theorem \ref{Thm:Whaples} tells us that $L$ has a $C_5$-extension.  Unlike what was done previously, let $L'$ be the compositum of all such extensions if $L'/F$ is finite, otherwise we take $L'$ to be the Galois closure (over $F$) of the compositum of enough $C_5$-extensions that $5^6\leq \deg(L'/L)<\infty$.  In either case, $\Gal(L'/F)$ is isomorphic to an extension of $A_5$ by a finite-dimensional $\F_5[A_5]$-module $V$.

From the subgroup lattice, we know $\Gal(L/K)\cong A_4$.  Maschke's theorem says $\F_5[A_4]$ is a semisimple ring.  Thus, $V$ is a direct sum of indecomposable $\F_5[A_4]$-modules, after restricting the action on $V$ to $A_4$.  If one of those indecomposables has dimension $1$, then as in previous arguments we get the stronger conclusion that $N_{\{5\}}\subseteq S(K)$.  Thus, we may as well reduce to the case that there are no dimension $1$ irreducibles present.

We have the following facts, as easily verified in Magma.  There are three irreducible $\F_5[A_5]$-modules, with dimensions $1$, $3$, and $5$; call the latter two $W_3$ and $W_5$ respectively.  Over $\F_5[A_4]$, there are still three irreducible modules, but now of dimensions $1$, $2$, and $3$; call the latter two $W_2'$ and $W_3'$.  The restriction of $W_3$ to $A_4$ is isomorphic to $W_3'$, and so it remains irreducible, whereas the restriction of $W_5$ to $A_4$ is isomorphic to $W_2'\oplus W_3'$.

In any case, note that $W_3'$ occurs as a summand of $V$, when restricted to the $A_4$ action.  Thus, there is an extension $M/K$ of degree $5^3$.  After appending $\mu_5$, it suffices to show that $M$ has a $C_5$-extension, by Corollary \ref{Cor:RootsOfUnity}.

We now perform an auxiliary computation, to show that $V$ has some additional structure.  If $5^6\leq \deg(L'/L)$, then $\dim_{\F_5}(V)\geq 6$.  We will show this same dimension bound holds if $L'$ happens to contain all $C_5$-extensions of $L$ (and $L'/F$ is finite).  From the subgroup lattice of $A_5$, there is a subgroup $H'\leq G$ isomorphic to $C_5$.  Fix one, and let $K'$ be its fixed field.  Note that $F$ has no $C_5$-extension, since $V$ has no dimension $1$ summand.  Hence, the premise of Proposition \ref{Prop:CpStartspInftyChain} is met, and thus the $C_5$-extension $L/K'$ is inside a $C_{25}$-extension.  We easily find (say, using another Magma computation) that if $H$ is a Sylow $5$-subgroup of an extension of $A_5$ by either $W_3$ or $W_5$, then there is no normal subgroup $H'\trianglelefteq H$ such that $H/H'\cong C_{25}$.  Thus, $V\neq W_3,W_5$, and so $\dim_{\F_5}(V)\geq 6$.

From previous limitations imposed on $V$, and from the fact that $V$ splits completely over $A_4$ into irreducibles, we know that $V$ must contain at least two copies of $W_3'$.  Up to group isomorphism, there is exactly one (split) extension of $A_4$ by $W_3'\oplus W_3'$; call it $A:=(W_3'\oplus W_3')\rtimes A_4$.  The group $A$ has a (unique up to isomorphism) central, nonsplit extension by $C_5$; call it $B$.  Lemma \ref{Lemma:MSinAction} says that $B$ occurs as a Galois group over $K$ lifting $A$.  Without loss of generality, the field $M$ constructed earlier was inside this given $A$-extension of $K$.  Every subgroup of $B$ of index $5^3$ contains an index $5$ normal subgroup.  Thus, $M$ has the needed $C_5$-extension.
\end{proof}

The previous lemma is again the best one can hope for.

\begin{lemma}\label{Lemma:A5Not5^2}
If $F$ is a field with a tidy $A_5$-extension, then $5^2,5^3\notin S(F)$.
\end{lemma}
\begin{proof}
We will only sketch the proof, as the ideas are similar to (but easier than) those found in the proof of Lemma \ref{Lemma:A5Not3^3}.  The main difference is that the $5$-part of the universal cover, as computed in \cite{Semmen}*{Example 5.4}, is six dimensional.  When restricted to $A_4$, it becomes a direct sum of two copies of the irreducible $3$-dimensional $\F_5[A_4]$-module (just as occurred in Lemma \ref{Lemma:A5Power5}).  Thus, $5^1$ and $5^2$ cannot occur as degrees over $K$, so $5^2$ and $5^3$ don't occur over the base field $F$.
\end{proof}

Putting this all together, we now have the optimal degree set for fields with an $A_5$ Galois extension.

\begin{thm}\label{Thm:A5}
If $F$ is a field with an $A_5$-extension, then
\[
\{1\}\sqcup 5\cdot (N_{\{3,5\}}\setminus \{5^1,5^2\})\sqcup 6\cdot (N_{\{2,3\}}\setminus (\{3^1,3^2,3^3\}\cdot N_{\{2\}}))\sqcup 10\cdot N_{\{2,3,5\}} \subseteq S(F)
\]
and equality can occur.
\end{thm}

The only remaining case is the full symmetric group $S_5$ of order $120$.  There are several factors that make this case harder than the previous ones.  First, Euclidean considerations arise, as in the following example.

\begin{example}
There is a \textup{(}necessarily Euclidean\textup{)} field $F$ with an $S_5$-extension but no degree $4$ extension.
\end{example}
\begin{proof}[Construction]
Consider the polynomial $f(x):=x^5-3x+1$.  It is irreducible in $\F_7$, so is irreducible over $\Q$.  There are exactly three real roots.  Thus, the Galois group over $\Q$ is a subgroup of $S_5$ containing a $5$-cycle and a transposition (complex conjugation), so the group is $S_5$.  The discriminant of $f(x)$ is $-59083$.  Letting $F_0=\Q(\sqrt{59083})$, then the unique quadratic extension in the splitting field of $f(x)$ over $F_0$ is $F_0(i)$.

For each integer $n\geq 0$, recursively construct $F_{n+1}$ from $F_n$ by adjoining all elements $\alpha\in \R\cap \overline{\Q}$ such that $[F_n(\alpha):F_n]\leq 3$.  Finally put $F:=\bigcup_{n\in \N}F_n$.

We can view each $F_{n+1}$ as the union of a countable sequence of (real) finite extensions of $F_n$, each of degree $2$ or $3$.  By Lemma \ref{Lemma:NaturalIrrational}, these finite extensions do not change the Galois group of $f(x)$, and hence $f(x)$ has an $S_5$ Galois group over each $F_n$, and also over the ultimate union $F$.

Now, $F$ is Euclidean, being a subfield of $\R$ whose positive elements all have square-roots.  We also claim that there is no cubic extension of $F$.  Let $g(x)\in F[x]$ be a cubic polynomial.  From how $F$ is defined, $g(x)\in F_n[x]$ for some integer $n\geq 0$.  If $g(x)$ is reducible over $F_n$, then $g(x)$ has a root in $F$.  On the other hand, if $g(x)$ is irreducible over $F_n$, then it has a real root, so $g(x)$ has a root in $F_{n+1}$, hence in $F$ again.

By considering all possible Galois closures of a degree $4$ extension, we see that this is incompatible with a field being both Euclidean and having no degree $3$ extensions.
\end{proof}

A second difficulty is handling power-of-$5$ extensions.  We do that as follows.

\begin{lemma}\label{Lemma:S5Power5}
If $F$ is a field with an $S_5$-extension, then
\[
5\cdot (N_{\{5\}}\setminus \{5^1,5^2\})=\{5\}\sqcup 5^4\cdot N_{\{5\}}\subseteq S(F).
\]
\end{lemma}
\begin{proof}
Let $L/F$ be Galois, with $\Gal(L/F)\cong S_5$.  For use later, write $F(\alpha)$ for the quadratic extension of $F$ in $L$.

We will follow, with modifications, the same ideas as in the proof of Lemma \ref{Lemma:A5Power5}.  Some parts are very similar.  For example, we can easily list the isomorphism types of irreducible $\F_5[S_5]$-modules as $W_{1,1}$, $W_{1,2}$, $W_{3,1}$, $W_{3,2}$, $W_{5,1}$, and $W_{5,2}$, where the first subscript is the dimension.  Likewise, there are five isomorphism types of irreducible $\F_5[S_4]$-modules; listing these as $W_{1,1}'$, $W_{1,2}'$, $W_2'$, $W_{3,1}'$, and $W_{3,2}'$, then we have the decompositions
\begin{align*}
 & W_{1,1}|_{S_4}\cong W_{1,1}',\qquad W_{1,2}|_{S_4}\cong W_{1,2}', \qquad W_{3,1}|_{S_4}\cong W_{3,1}',\qquad W_{3,2}|_{S_4}\cong W_{3,2}',\\
 & W_{5,1}|_{S_4}\cong W_2'\oplus W_{3,1}',\qquad W_{5,2}|_{S_4}\cong W_2'\oplus W_{3,2}'.
\end{align*}
The dimension analysis in Lemma \ref{Lemma:A5Power5} also works similarly, so we obtain $\dim_{\F_5}(V)\geq 6$, with $V$ defined as before.

If $W'$ is any irreducible $\F_5[S_4]$-module, then by a direct computation there is a nonsplit central extension of $(W'\oplus W')\rtimes S_4$ by the trivial module $\F_5$.  Thus, in those cases, the analysis in the proof of Lemma \ref{Lemma:A5Power5} continues to apply.

By some simple case analysis, the only remaining possibility (that doesn't immediately give us a stronger conclusion than needed) is when $V|_{S_4}\supseteq W_{3,1}'\oplus W_{3,2}'$.  (In fact, another quick computation tells us that the equality $V|_{S_4}= W_{3,1}'\oplus W_{3,2}'$ holds in the universal $5$-Frattini cover of $S_5$, so this is the best possible reduction.)  Unfortunately, $(W_{3,1}'\oplus W_{3,2}')\rtimes S_4$ does not have a nonsplit central extension by $\F_5$, so the machinery using the Merkurjev-Suslin theorem does not directly apply.

Fix an extension $K/F$ of degree $5$ in $L$.  From the structure of $V|_{S_4}$, and the Schur-Zassenhaus theorem, we do know that $K$ has an extension $M/K$ of degree $5^3$ in $L'$ (or better, in a Galois extension with Galois group $(W_{3,1}'\oplus W_{3,2}')\rtimes S_4$).  The analysis in the proof of Lemma \ref{Lemma:A5Power5} shows that $M(\alpha,\mu_5)$ has a $C_5$-extension.  Note that $M(\alpha,\mu_5)/M$ is a Galois extension, with Galois group having exponent $2$ or $4$.  Thus, using previous arguments involving Lemma \ref{Lemma:GroupExt}, we conclude that $M$ has extensions of every power-of-$5$ order.
\end{proof}

With this lemma in place, we can now handle degree sets that contain $5$.

\begin{thm}
If $F$ is a field with $5\in S(F)$, then $N_{\{5\}}\setminus\{5^2,5^3\}\subsetneq S(F)$.  No other integer needs to belong to $S(F)$.
\end{thm}

\section{Final thoughts}

Understanding $S(F)$, when $F$ is a field with an $S_5$-extension, is significantly more difficult than previous cases.  In \cite{Fried}, it was left as an open question to describe the real Frattini cover of $S_5$.  Modern LLMs seem to be able to now answer that question, and we plan to address this question in a future paper.  There is a second obstacle that neither we nor LLMs were yet able to overcome; namely, generalizing the results of Lemma \ref{Lemma:A5Power3}.  In that lemma, $\Gal(L/F)\cong A_5$ and $\Gal(L/K)\cong D_5$.  When we generalize to $\Gal(L/F)\cong S_5$, then we instead get $\Gal(L/K)\cong F_5$, which has a $C_4$ quotient.  Unfortunately, degree $3$ extensions do not generally lift through $C_4$-extensions; there is an irreducible action of $C_4$ on $C_3^2$.

On the other hand, Lemma \ref{Lemma:A5Power3} can be shown to hold if the absolute Galois group is the \emph{universal} Frattini cover of $S_5$.  Thus, handling power-of-$3$ degrees (after a degree $6$ extension) becomes a question of whether there is some \emph{arithmetic obstruction}.  Obstructions that force passage to a quotient of the universal Frattini cover are possible, as the existence of Euclidean fields has shown us, as does the dichotomy in \cite{Ware}.  We thus ask:

\begin{question}
Is there a field $F$ with an $S_5$-extension that has no extension of degree $6\cdot 3^5$?
\end{question}

One of the motivations for this paper was determining a stronger version of the fundamental theorem of algebra, in terms of degree sets.  In that direction, it would be helpful to know whether or not the following is true:

\begin{question}\label{Question:FiniteSimple}
Let $G$ be a finite simple group.  Does there exist a least degree set $S\subseteq \N$ for fields with $G$-extensions?  In other words, does there exist a set $S$ and a field $F$ with a $G$-extension such that $S=S(F)$, and $S$ also is contained in the degree set of every field with a $G$-extension?
\end{question}

If the answer to Question \ref{Question:FiniteSimple} is negative, one could instead ask whether there are finitely many minimal degree sets for fields with $G$-extensions.

\section*{Acknowledgements}

We have used LLMs to perform literature searches, test new ideas, learn new concepts, formalize in Lean the results of the paper, and help us correct errors in the paper.  We did not use them to generate any text included in the paper, and (up to minor corrections) proof ideas were our own.

This work was partially supported by a grant from the Simons Foundation (\#963435 to Pace P.\ Nielsen).

\DefineName{user491858}{user491858}


\end{document}